\documentclass[11pt]{amsart}
\usepackage{amsmath,amssymb,amsthm}
\usepackage{booktabs}
\usepackage{tikz}
\usepackage[hidelinks]{hyperref}

\newtheorem{theorem}{Theorem}[section]
\newtheorem{proposition}[theorem]{Proposition}
\newtheorem{lemma}[theorem]{Lemma}
\newtheorem{corollary}[theorem]{Corollary}
\theoremstyle{definition}
\newtheorem{definition}[theorem]{Definition}

\theoremstyle{remark}
\newtheorem{remark}[theorem]{Remark}

\newcommand{\Tbar}[1]{\overline{T(#1)}}
\newcommand{\pg}{\mathrm{pg}}
\newcommand{\rel}{\operatorname{rel}}

\begin{document}

\title[Pairs of lines in a hypothetical $\pg(6,10,5)$]{Pairs of lines in a hypothetical partial geometry $\pg(6,10,5)$}

\author{Nozomu Watanabe}
\address{Master's Program in Computer Science, Degree Programs in Systems and Information Engineering, Graduate School of Science and Technology, University of Tsukuba, Tsukuba, Ibaraki 305-8573, Japan}
\email{s2520692@u.tsukuba.ac.jp}


\begin{abstract}
The complement of the triangular graph $T(14)$ is a strongly regular graph with parameters $(91,66,45,55)$.
It is pseudo-geometric with respect to a partial geometry $\pg(6,10,5)$, and it is not known whether such a partial geometry exists.
A partial geometry $\pg(6,10,5)$ can be modeled on the complete graph $K_{14}$:
its points are the edges of $K_{14}$, and its lines are $143$ perfect matchings, any two of which share at most one edge.
We classify pairs of lines by the cycle type of their union, which gives eight relations.
By exhaustive computer searches in which one relation is forbidden, we prove that every $\pg(6,10,5)$, if it exists,
contains pairs of lines in each of the relations $(6,1)$, $(4,2,1)$, and $(7)$.
For $(6,1)$, such a pair exists among the lines through any two noncollinear points.
This information does not follow from Delsarte's linear programming bound,
which still allows $143$ lines when any two of these relations are excluded.
We also estimate the size of the corresponding searches for the remaining five relations.
\end{abstract}

\maketitle

\section{Introduction}

A $k$-regular graph $\Gamma$ on $v$ vertices is \emph{strongly regular} with parameters $(v,k,\lambda,\mu)$
if any two adjacent vertices have exactly $\lambda$ common neighbors and any two nonadjacent vertices have exactly $\mu$ common neighbors.

\begin{definition}
A \emph{partial geometry} $\pg(s,t,\alpha)$ is an incidence structure of points and lines with the following properties.
\begin{enumerate}
\item[(a)] Every line is incident with $s+1$ points, and every point is incident with $t+1$ lines.
\item[(b)] Two distinct lines are incident with at most one common point.
\item[(c)] If a point $p$ is not incident with a line $L$, then exactly $\alpha$ points of $L$ are collinear with $p$.
\end{enumerate}
\end{definition}

The \emph{point graph} of a partial geometry has the points as vertices, and two points are adjacent if they are collinear.
The point graph of a $\pg(s,t,\alpha)$ is strongly regular with parameters
\begin{equation}\label{eq:pgparams}
v=\frac{(s+1)(st+\alpha)}{\alpha},\quad k=s(t+1),\quad \lambda=s-1+t(\alpha-1),\quad \mu=\alpha(t+1).
\end{equation}
A strongly regular graph is \emph{geometric} if it is the point graph of a partial geometry,
and \emph{pseudo-geometric} if its parameters have the form \eqref{eq:pgparams}.
A pseudo-geometric graph need not be geometric, and in general the parameters alone do not decide the question;
see \cite[Section~8.6]{BvM22} for background.

For $m\ge 3$, let $\Tbar{2m}$ denote the complement of the triangular graph $T(2m)$.
Its vertices are the $2$-subsets of a $2m$-set, and two vertices are adjacent if they are disjoint.
The graph $\Tbar{2m}$ is pseudo-geometric with respect to $\pg(m-1,\,2m-4,\,m-2)$ \cite{DC79}.
For example, the $15$ edges and the $15$ perfect matchings of $K_6$ form a $\pg(2,2,1)$
(the generalized quadrangle of order $2$), whose point graph is $\Tbar{6}$.

The following facts on the geometricity of $\Tbar{2m}$ are known.
\begin{itemize}
\item $\Tbar{q+2}$ is geometric for $q=2^i$, $i\ge 2$.
      Let $\mathcal{H}$ be a hyperoval in the projective plane $\mathrm{PG}(2,q)$.
      The secants of $\mathcal{H}$ as points and the points not on $\mathcal{H}$ as lines form a partial geometry with point graph $\Tbar{q+2}$.
      It is the dual of the partial geometry given by a construction of Thas \cite{Tha73,Tha74} and Wallis \cite{Wal73}.
\item There are exactly two partial geometries $\pg(4,6,3)$ up to isomorphism \cite{Mat81} (see also \cite[Section~8.6.2]{BvM22}), and their point graph is $\Tbar{10}$
      (in \cite{Mat81}, they are denoted by $\pg(5,7,3)$).
      Gezek and Tonchev confirmed this classification by computer,
      and showed that only one of the two arises from a hyperoval in the projective plane of order $8$ in this way \cite{GT22}.
\item $\Tbar{8}$ is not geometric \cite{DC79}.
      That $\Tbar{12}$ is not geometric was shown by computer by Lam, Thiel, Swiercz, and McKay \cite{LTSM83};
      Bright, Cheung, Stevens, Kotsireas, and Ganesh \cite{BCSKG20} reran this search with a SAT solver and produced nonexistence certificates.
\end{itemize}
Hence $\Tbar{14}$ is the smallest case in which geometricity is open.
It has parameters $(91,66,45,55)$ and is pseudo-geometric with respect to $\pg(6,10,5)$.
Since $T(n)$ is determined by its parameters for $n\neq 8$ \cite{Con58,Cha59,Hof60} (see \cite[Section~1.1.17]{BvM22} for the history),
$\Tbar{14}$ is the only strongly regular graph with these parameters.
Thus $\Tbar{14}$ is geometric if and only if a $\pg(6,10,5)$ exists, and this is open \cite{BrouwerTable}.

This existence problem has a simple combinatorial reformulation.
Choose $143$ of the $135135$ ways to split $14$ people into $7$ pairs.
Is it possible that, for any four people $a,b,c,d$, each of the pairings ``$ab$ and $cd$'', ``$ac$ and $bd$'', and ``$ad$ and $bc$'' appears in exactly one of the chosen splittings?
Such a choice is exactly a $\pg(6,10,5)$ (Proposition~\ref{prop:model}).

In his Ph.D. thesis, Behbahani \cite[Section~5.5]{Beh09} showed by computer search that a $\pg(6,10,5)$ has no automorphism of order $5$, $7$, $11$, or $13$.
In joint work with Penttila, Cooper \cite[Theorems~7.10 and~7.11]{Coo15} also excluded automorphisms of order $13$ and $11$ by computer,
and Prince \cite{Pri97} showed earlier that the automorphism group of a $\pg(6,10,5)$ does not contain a Frobenius group of order $39$.
Our approach is complementary: we do not assume any symmetry.
Geometricity of $\Tbar{14}$ is also equivalent to the existence of a hyperfactorization of index $1$ of $K_{14}$,
that is, a family of perfect matchings such that any two disjoint edges are contained in exactly one member;
see \cite{BJV91} and the references there.
Bamberg and Klawuhn \cite{BK26} studied this problem in the association scheme of perfect matchings,
in which pairs of perfect matchings are classified by the cycle type of their union, and noted that the existence is unknown.

In this paper we use the same classification.
For two perfect matchings $L$ and $M$ of $K_{14}$, the union $L\cup M$ (with multiplicity) is a disjoint union of cycles of even length,
where a common edge counts as a cycle of length $2$.
Halving the cycle lengths gives a partition of $7$, which we call the \emph{relation} of $L$ and $M$.
In a $\pg(6,10,5)$, eight relations are possible (Section~\ref{sec:model}).
Our main result is the following.

\begin{theorem}\label{thm:main}
If a partial geometry $\pg(6,10,5)$ exists, then it contains
\begin{enumerate}
\item two lines in relation $(6,1)$,
\item two lines in relation $(4,2,1)$, and
\item two lines in relation $(7)$.
\end{enumerate}
\end{theorem}

The proof is by exhaustive computer search.
For each of the three relations, we add the condition that no two lines are in this relation and show that the search finds no solution.
We used three search programs; we describe them in Section~\ref{sec:search} and verify the results in several ways in Section~\ref{sec:verification}.
For the relation $(6,1)$, the search shows more:
for any two noncollinear points $p$ and $q$, two of the lines through $p$ or $q$ are in relation $(6,1)$ (Corollary~\ref{cor:local61}).

The paper is organized as follows.
Section~\ref{sec:model} describes the model on $K_{14}$ and the eight relations.
Section~\ref{sec:search} describes the search, and Section~\ref{sec:results} gives the results.
Section~\ref{sec:verification} reports checks of the computations.
Section~\ref{sec:discussion} compares the results with Delsarte's linear programming bound and estimates the size of the searches for the remaining relations.
Section~\ref{sec:conclusion} lists open problems.

\section{The model on \texorpdfstring{$K_{14}$}{K14}}\label{sec:model}

Let $X=\{0,1,\dots,9,A,B,C,D\}$ be a set of $14$ elements.
We write an edge $\{x,y\}$ of the complete graph $K_{14}$ on $X$ as $xy$,
and a perfect matching $\{\{0,1\},\{2,3\},\dots\}$ as $\{01,23,\dots\}$.

\begin{proposition}\label{prop:model}
Let $\mathcal{L}$ be a family of $143$ perfect matchings of $K_{14}$.
The following are equivalent.
\begin{enumerate}
\item[(i)] The incidence structure with the $91$ edges of $K_{14}$ as points, the members of $\mathcal{L}$ as lines, and inclusion as incidence is a $\pg(6,10,5)$.
\item[(ii)] Any two members of $\mathcal{L}$ share at most one edge.
\end{enumerate}
Moreover, every $\pg(6,10,5)$ is isomorphic to such a structure.
\end{proposition}

\begin{proof}
(i)$\Rightarrow$(ii) follows from axiom (b).

(ii)$\Rightarrow$(i).
Call a pair of disjoint edges an \emph{item}.
There are $91\cdot 66/2=3003$ items, and a perfect matching contains $\binom{7}{2}=21$ items.
If two members of $\mathcal{L}$ contain the same item, they share two edges.
Hence by (ii) every item lies in at most one member of $\mathcal{L}$.
Since $143\cdot 21=3003$, every item lies in exactly one member of $\mathcal{L}$.
We now check the axioms.
Every line has $7$ points.
A point $e$ lies in $\binom{12}{2}=66$ items, one for each edge disjoint from $e$, and every line through $e$ contains $6$ of them, so $e$ lies on exactly $11$ lines.
Thus (a) holds with $s=6$ and $t=10$, and (b) is (ii).
Two distinct points are collinear if and only if they are disjoint edges:
if they lie on a common line they are disjoint, and two disjoint edges form an item, which lies on a line.
Let $e=uv$ be a point not on a line $L$.
Since $L$ is a perfect matching not containing $e$, the vertices $u$ and $v$ lie on two different edges of $L$,
and the other $5$ edges of $L$ are disjoint from $e$.
Hence exactly $5$ points of $L$ are collinear with $e$, which is (c) with $\alpha=5$.

For the last statement, let $\mathcal{S}$ be a $\pg(6,10,5)$.
Its point graph is strongly regular with parameters $(91,66,45,55)$, so it is isomorphic to $\Tbar{14}$ \cite{Con58,Cha59,Hof60}.
Using such an isomorphism, we identify the points with the edges of $K_{14}$,
so that two points are collinear if and only if the corresponding edges are disjoint.
The $7$ points of a line are pairwise collinear, so they correspond to $7$ pairwise disjoint edges, that is, a perfect matching of $K_{14}$.
We assign this perfect matching to the line; then a point lies on the line if and only if its edge belongs to the perfect matching.
By (b), two distinct lines share at most one point, so they are assigned distinct perfect matchings.
Since a $\pg(6,10,5)$ has $91\cdot 11/7=143$ lines, we obtain a family $\mathcal{L}$ of $143$ perfect matchings,
and $\mathcal{S}$ is isomorphic to the structure in~(i) for $\mathcal{L}$.
\end{proof}

In the reformulation of the introduction, the people are the elements of $X$, the pairs are the edges, and the splittings are the perfect matchings.
The condition there says that every item lies in exactly one chosen perfect matching.

Proposition~\ref{prop:model} is known in other terms.
A family of perfect matchings of $K_{2m}$ in which every item lies in exactly one member is called an abstract hyperoval of order $2m-2$,
and De Clerck \cite{DC79} showed that abstract hyperovals of order $2s$ are equivalent to partial geometries $\pg(s,2s-2,s-1)$;
see \cite[Example~4.3]{BK26} and \cite[Section~6.3]{Coo15}.
The computer search of Lam, Thiel, Swiercz, and McKay \cite{LTSM83} for $\Tbar{12}$ used the same description with $K_{12}$.

\begin{definition}
Let $L$ and $M$ be perfect matchings of $K_{14}$.
The multigraph $L\cup M$ is a disjoint union of cycles of even length, where an edge in $L\cap M$ is a cycle of length $2$.
The partition of $7$ obtained by halving the cycle lengths is the \emph{relation} $\rel(L,M)$ of $L$ and $M$.
\end{definition}

Permutations of $X$ preserve relations.
The identification of the points with the edges of $K_{14}$ in Proposition~\ref{prop:model} is unique up to a permutation of $X$:
an automorphism of $\Tbar{14}$ is an automorphism of $T(14)$, the line graph of $K_{14}$,
so by Whitney's theorem \cite{Whi32} it is induced by a permutation of $X$.
Hence the relation of two lines of a $\pg(6,10,5)$ does not depend on the identification.

\begin{figure}[ht]
\centering
\begin{tikzpicture}[scale=0.85,
  v/.style={circle,draw,minimum size=6mm,inner sep=0pt,font=\small},
  l0/.style={thick}, m/.style={thick,dashed}]
  \foreach \lab/\ang in {0/112.5,1/67.5,4/22.5,5/-22.5,7/-67.5,6/-112.5,3/-157.5,2/157.5}
    \node[v] (n\lab) at (\ang:1.6) {$\lab$};
  \draw[l0] (n0)--(n1); \draw[l0] (n4)--(n5); \draw[l0] (n7)--(n6); \draw[l0] (n3)--(n2);
  \draw[m] (n1)--(n4); \draw[m] (n5)--(n7); \draw[m] (n6)--(n3); \draw[m] (n2)--(n0);
  \node[v] (n8) at (3.6,0.8) {$8$}; \node[v] (n9) at (5.0,0.8) {$9$};
  \node[v] (nA) at (3.6,-0.8) {$A$}; \node[v] (nB) at (5.0,-0.8) {$B$};
  \draw[l0] (n8)--(n9); \draw[l0] (nA)--(nB); \draw[m] (n9)--(nB); \draw[m] (n8)--(nA);
  \node[v] (nC) at (6.6,0.8) {$C$}; \node[v] (nD) at (6.6,-0.8) {$D$};
  \draw[l0] (nC) to[bend right=35] (nD); \draw[m] (nC) to[bend left=35] (nD);
  \node[font=\small] at (0,-2.3) {length $8$};
  \node[font=\small] at (4.3,-2.3) {length $4$};
  \node[font=\small] at (6.6,-2.3) {length $2$};
\end{tikzpicture}
\caption{The union of $L_0=\{01,23,45,67,89,AB,CD\}$ (solid) and $M=\{02,14,36,57,8A,9B,CD\}$ (dashed).
The cycles have lengths $8$, $4$, and $2$, so $\rel(L_0,M)=(4,2,1)$.}
\label{fig:union}
\end{figure}
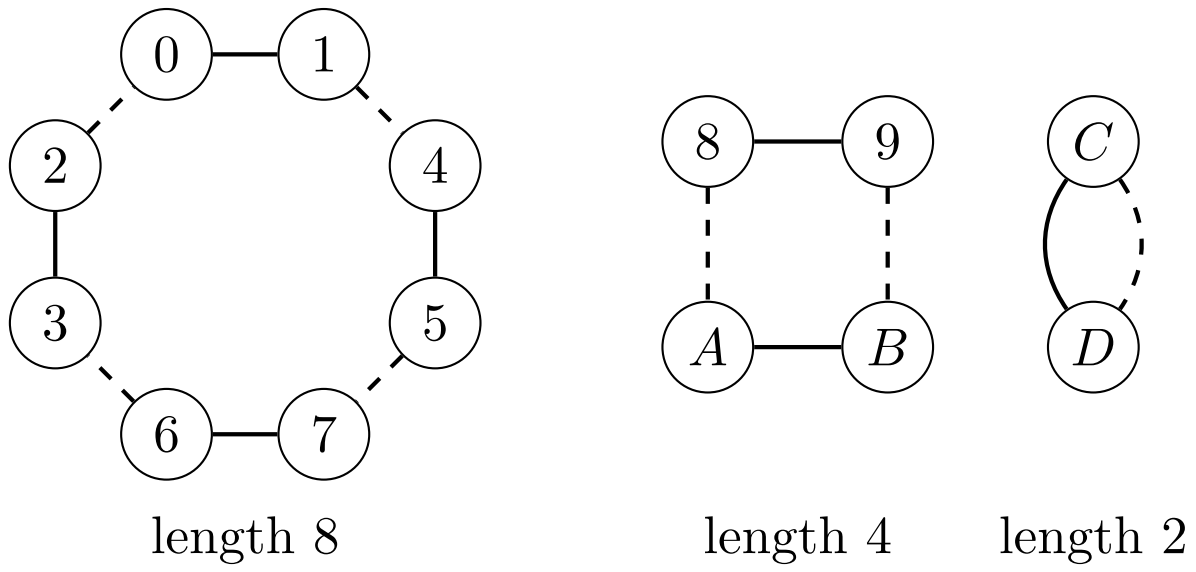

For example, the perfect matchings
\[
L_0=\{01,23,45,67,89,AB,CD\},\qquad M=\{02,14,36,57,8A,9B,CD\}
\]
are in relation $(4,2,1)$; see Figure~\ref{fig:union}.

By Proposition~\ref{prop:model}, two lines of a $\pg(6,10,5)$ share at most one edge,
so their relation has at most one part equal to $1$.
This leaves the eight relations in Table~\ref{tab:types}.
The number of perfect matchings in relation $\mu$ with a fixed perfect matching is $2^7\,7!/z_{2\mu}$,
where $z_{2\mu}=\prod_i (2i)^{m_i}m_i!$ and $m_i$ is the number of parts of $\mu$ equal to $i$ \cite[Chapter~VII, (2.3)]{Mac95}.
A relation ending with $1$ means that the two lines meet in one point; otherwise the two lines are disjoint.

\begin{table}[ht]
\centering
\caption{The number of perfect matchings of $K_{14}$ in each relation with a fixed perfect matching $L_0$ (out of the $135134$ others).}
\label{tab:types}
\begin{tabular}{lrlr}
\toprule
\multicolumn{2}{c}{meeting in one point} & \multicolumn{2}{c}{disjoint}\\
\midrule
$(6,1)$     & $26880$ & $(7)$     & $46080$\\
$(4,2,1)$   & $10080$ & $(5,2)$   & $16128$\\
$(3,3,1)$   & $4480$  & $(4,3)$   & $13440$\\
$(2,2,2,1)$ & $840$   & $(3,2,2)$ & $3360$\\
\bottomrule
\end{tabular}

\smallskip
{\footnotesize The remaining $13846$ perfect matchings share two or more edges with $L_0$.}
\end{table}

\begin{lemma}\label{lem:transitive}
Let $(L,M)$ and $(L',M')$ be ordered pairs of perfect matchings of $K_{14}$ with $\rel(L,M)=\rel(L',M')$.
Then there is a permutation $\sigma$ of $X$ with $\sigma(L)=L'$ and $\sigma(M)=M'$.
\end{lemma}

\begin{proof}
The cycles of $L\cup M$ alternate between edges of $L$ and edges of $M$, and the same holds for $L'\cup M'$.
Since the two unions have the same cycle lengths, we can map each cycle of $L\cup M$ onto a cycle of the same length of $L'\cup M'$
so that edges of $L$ go to edges of $L'$.
This defines $\sigma$.
\end{proof}

\begin{remark}\label{rem:pencil}
Let $e$ be a point of a $\pg(6,10,5)$.
Removing $e$ from the $11$ lines through $e$ gives $11$ perfect matchings of the complete graph $K_{12}$ on $X\setminus e$,
and they partition its edges.
So the lines through $e$ form a one-factorization of $K_{12}$.
Two lines through $e$ are in relation $(6,1)$ if and only if the union of the corresponding perfect matchings of $K_{12}$ is a Hamiltonian cycle.
In the classification of Dinitz, Garnick, and McKay \cite[Section~2]{DGM94}, such pairs are called pairs of type~$4$.
\end{remark}

\section{The search}\label{sec:search}

\subsection{Forbidding a relation}
Let $\rho$ be one of the eight relations.
We search exhaustively for a $\pg(6,10,5)$ in which no two lines are in relation $\rho$.
If the search finds no solution, then every $\pg(6,10,5)$ contains two lines in relation $\rho$.

The search fills \emph{blocks}, which are sets of candidate lines.

\begin{lemma}\label{lem:blocks}
The following $143$ sets partition the set of perfect matchings of $K_{14}$:
\begin{itemize}
\item $B_x$ for $x\in X\setminus\{0,1,2\}$: the perfect matchings containing $01$ and $2x$;
\item $B_{a,b}$ for distinct $a,b\in X\setminus\{0,1\}$: the perfect matchings containing $0a$ and $1b$.
\end{itemize}
Each block has $9!!=945$ members, and every $\pg(6,10,5)$ has exactly one line in each block.
\end{lemma}

\begin{proof}
A perfect matching containing $01$ contains $2x$ for a unique $x$, and one not containing $01$ contains $0a$ and $1b$ for unique $a\neq b$.
The members of a block are given by the perfect matchings of the remaining $10$ vertices, and there are $9!!$ of them.
Each block is the set of perfect matchings containing a fixed item,
and by the proof of Proposition~\ref{prop:model} every item lies in exactly one line.
\end{proof}

Permutations of $X$ preserve relations, so they map solutions to solutions.
So we may fix the first line as $L_0=\{01,23,45,67,89,AB,CD\}$.
After part~(1) of Theorem~\ref{thm:main} is proved, Lemma~\ref{lem:transitive} allows us to also fix a second line
\[
L_1=\{01,24,36,58,7A,9C,BD\},
\]
which is in relation $(6,1)$ with $L_0$.

\subsection{Three search programs}
We call two perfect matchings \emph{compatible} if they share at most one edge and their relation is not the forbidden one.

\emph{Basic search.}
The blocks are filled in the order $B_3,B_4,\dots,B_D$, followed by $B_{2,3},B_{2,4},\dots,B_{2,D},B_{3,2},\dots,B_{D,C}$
(increasing $a$, and increasing $b$ for the same $a$, with $0<1<\dots<9<A<B<C<D$); note $L_0\in B_3$ and $L_1\in B_4$.
In each block, the $945$ candidates are tried in a fixed order.
This is a depth-first search that accepts a candidate only if it is compatible with all lines chosen so far.
The nodes of the search tree are the families of pairwise compatible lines that consist of one line in each of the first $k$ blocks,
for some $k$, and contain the fixed lines.
So the set of nodes does not depend on the order of the candidates.

\emph{Algorithm A.}
The order of the blocks is the same, with two improvements.
\begin{itemize}
\item The compatibility of candidates is computed in advance and stored as a table of bit strings.
\item Forward checking \cite{HE80}: the remaining candidates of each unfilled block of Lemma~\ref{lem:blocks} are stored as a string of $945$ bits.
Each time a line is placed, the string of every unfilled block is intersected (bitwise AND) with the corresponding row of the table.
If a block has no candidate left, the branch is cut.
\end{itemize}
As in the basic search, the set of nodes does not depend on the order of the candidates.

\emph{Algorithm B.}
This algorithm uses the same table and forward checking, but different blocks and a different order.
Each of the following blocks is the set of perfect matchings containing a given item.
\begin{itemize}
\item Lines $1$--$11$: the lines containing $01$ and $2x$, for $x=3,\dots,D$ in this order.
The first line is $L_0$ ($x=3$), and the second line ($x=4$) is $L_1$.
Since $L_1$ contains $BD$, the line through $01$ and $BD$ is known from the start; this is used for lines $22$--$30$.
\item Lines $12$--$21$: the lines containing $23$ and $xD$, for $x=4,\dots,B,0,1$ in this order.
The case $x=C$ is omitted because it is $L_0$.
\item Lines $22$--$30$: let $z$ be the partner of $4$ in the $19$th line, which contains $23$ and $BD$.
These are the nine lines containing $BD$ and $4x$ for $x=5,\dots,A,C,0,1,3$ in this order,
omitting $x=2$ (the second line) and $x=z$ (the $19$th line).
\item Lines $31$--$143$: the $143$ blocks of Lemma~\ref{lem:blocks} with $0,1,2$ replaced by $4,5,C$
(the lines containing $45$ and $xC$, or $4a$ and $5b$).
A block that contains a line already placed is regarded as filled.
At this stage three lines through a point $4a$ with $a\in\{6,7,8,9,A,C\}\setminus\{z\}$ are already fixed.
Line $31$ is chosen from the blocks containing such a point $4a$, by the minimum remaining values (MRV) heuristic \cite{HE80},
that is, from the block with the fewest candidates.
Lines $32$--$38$ fill the remaining seven blocks containing the same point $4a$ by MRV,
and from line $39$ on, all remaining blocks are filled by MRV.
\end{itemize}
Forward checking is applied, from the beginning of the search, to all unfilled blocks of the four stages above;
the blocks $B_{a,b}$ of Lemma~\ref{lem:blocks} are not used.
Before $z$ is known, the blocks of lines containing $BD$ and $4x$ are checked for all ten values of $x$;
each of them contains exactly one line of any solution.
The number of remaining candidates (the number of ones in the bit string) is also used for MRV.
Ties are broken by the following order of the blocks:
first the blocks of lines containing $45$ and $xC$ for $x=0,1,2,3,6,\dots,B,D$,
then the blocks of lines containing $4y$ and $5x$ for $y=6,\dots,D,0,1,2,3$ and increasing $x$.
Every item lies in exactly one line of a solution, so each block contains exactly one line of any solution,
unless that line has already been placed.
Since the last stage uses a partition of all perfect matchings, Algorithm B examines every solution containing the fixed lines.

\section{Results}\label{sec:results}

Table~\ref{tab:results} summarizes the searches.
In each case the search terminated without finding a solution.

\begin{table}[ht]
\centering
\caption{Exhaustive searches with one relation forbidden. None of them found a solution.
``Recursive calls'' is the number of nodes of the search tree, that is, the number of families of lines that the search accepted
(for Algorithms A and B, after forward checking), including the root, which consists of the fixed lines.
``Max.\ lines'' is the largest number of lines in such a family, including the fixed lines.}
\label{tab:results}
\begin{tabular}{lllrrr}
\toprule
Forbidden & Search & Fixed lines & Recursive calls & Max.\ lines & Time (s)\\
\midrule
$(6,1)$   & basic & $L_0$      & $2{,}782{,}441$      & $19$ & $268$\\
$(4,2,1)$ & A     & $L_0,L_1$  & $48{,}388{,}599{,}531$ & $23$ & $162{,}118$\\
$(4,2,1)$ & B     & $L_0,L_1$  & $28{,}478{,}730{,}115$ & $23$ & $199{,}643$\\
$(7)$     & B     & $L_0,L_1$  & $488{,}152{,}567$     & $9$  & $17{,}800$\\
\bottomrule
\end{tabular}

\smallskip
{\footnotesize Environment: Intel Core i7-1165G7 (2.80\,GHz), 16\,GB memory, WSL~2 (Ubuntu 20.04) on Windows 11,
GCC 14.3.0 with \texttt{-O3 -march=native}; one thread.
The times do not include the construction of the compatibility table.
The logs of these runs are available with the source code (see the data availability statement).}
\end{table}

\begin{proof}[Proof of Theorem~\ref{thm:main}]
Part~(1) follows from the basic search with $L_0$ fixed.
By part~(1) and Lemma~\ref{lem:transitive}, we may fix $L_0$ and $L_1$; parts~(2) and~(3) then follow from the searches with $L_0$ and $L_1$ fixed.
In all cases no solution exists (Table~\ref{tab:results}).
\end{proof}

By Remark~\ref{rem:pencil}, part~(1) can be stated in terms of one-factorizations of $K_{12}$.

\begin{corollary}\label{cor:hamiltonian}
If a $\pg(6,10,5)$ exists, then for some point $e$, the one-factorization of $K_{12}$ given by the lines through $e$
contains two perfect matchings whose union is a Hamiltonian cycle.
\end{corollary}

The search for $(6,1)$ gives more.
In the basic search, the first $11$ blocks $B_3,\dots,B_D$ consist of the lines through the point $01$,
and the next $11$ blocks $B_{2,3},\dots,B_{2,D}$ consist of the lines through the point $02$.
Since the search placed at most $19$ lines, all branches were cut within these $22$ blocks.

\begin{corollary}\label{cor:local61}
Let $p$ and $q$ be two noncollinear points of a $\pg(6,10,5)$.
Then two of the $22$ lines through $p$ or $q$ are in relation $(6,1)$.
\end{corollary}

\begin{proof}
The points $p$ and $q$ are edges with a common vertex, and no line contains both of them.
Suppose that no two of the $22$ lines through $p$ or $q$ are in relation $(6,1)$.
Apply a permutation of $X$ that maps $p$ to $01$ and $q$ to $02$.
The $11$ lines through $01$ partition the edges of the complete graph on $X\setminus\{0,1\}$,
so exactly one of them lies in each block $B_x$.
Similarly, exactly one of the $11$ lines through $02$ contains $1b$ for each $b\in X\setminus\{0,1,2\}$,
so exactly one of them lies in each block $B_{2,b}$.
The line through $01$ that contains $23$ can be mapped to $L_0$ by a permutation of $X$ that fixes $0$, $1$, $2$, and $3$.
Then the $22$ lines are pairwise compatible, one in each of the first $22$ blocks, and the first one is $L_0$.
This contradicts the result of the basic search.
\end{proof}

\begin{corollary}\label{cor:count61}
A $\pg(6,10,5)$, if it exists, contains at least $31$ pairs of lines in relation $(6,1)$.
\end{corollary}

\begin{proof}
Let $L$ and $M$ be lines in relation $(6,1)$, and let $e$ be their common point.
We count the pairs $\{p,q\}$ of noncollinear points such that each of $L$ and $M$ passes through $p$ or $q$.
If $e\in\{p,q\}$, the other point is one of the $24$ points that are not collinear with $e$.
Otherwise, since a line does not contain two noncollinear points,
one of $p$ and $q$ lies on $L$, the other lies on $M$, and neither is $e$.
The $12$ edges of $(L\cup M)\setminus\{e\}$ form a cycle of length $12$ in which the edges of $L$ and $M$ alternate,
so each edge of $L\setminus\{e\}$ has a common vertex with exactly two edges of $M\setminus\{e\}$.
This gives $12$ pairs.
Hence each pair of lines in relation $(6,1)$ is counted for exactly $36$ pairs of noncollinear points.
There are $91\cdot 24/2=1092$ pairs of noncollinear points, and by Corollary~\ref{cor:local61} each of them is counted at least once.
Hence there are at least $\lceil 1092/36\rceil=31$ pairs of lines in relation $(6,1)$.
\end{proof}

\section{Verification}\label{sec:verification}

To increase confidence in the computer proof, we made the following checks.

\emph{One-factorizations of $K_{12}$.}
In the basic search with $(6,1)$ forbidden, the first $11$ lines are the lines through the point $01$,
so by Remark~\ref{rem:pencil} they form a one-factorization of $K_{12}$ without pairs of type~$4$
that contains the one-factor $\{23,45,67,89,AB,CD\}$.
Conversely, each such one-factorization appears exactly once.
The search completed these $11$ lines in $26112$ ways.
We wrote these completions to a file with a copy of the search program that only adds this output,
and classified them up to isomorphism with nauty \cite{MP14}.
There are two classes, with automorphism groups of orders $660$ and $20$.
Since the one-factor $\{23,45,67,89,AB,CD\}$ is fixed, a class with automorphism group $G$ appears $12!/(945\,|G|)$ times;
this gives $768$ and $25344$, which add up to $26112$.
A separate program that enumerates these one-factorizations directly gives the same numbers.
The automorphism group of order $660$ is doubly transitive on the $12$ vertices,
and the union of any two factors consists of two cycles of length $6$.
By the classification of Cameron and Korchm\'aros \cite{CK93}, this is the sporadic one-factorization of $K_{12}$
with a doubly transitive automorphism group.
The automorphism group of order $20$ has orbits of sizes $1$, $1$, $5$, and $5$ on the vertices.
Every one-factorization of $K_{12}$ is isomorphic to one that contains $\{23,45,67,89,AB,CD\}$.
Hence, up to isomorphism, $K_{12}$ has exactly two one-factorizations without pairs of type~$4$.
This is consistent with the classification of Dinitz, Garnick, and McKay \cite{DGM94}:
they found exactly one one-factorization of $K_{12}$ with an automorphism group of order $660$ and two with an automorphism group of order $20$ \cite[Table~1]{DGM94},
and they note that there is a unique one-factorization of $K_{12}$ in which the union of any two factors consists of two cycles of length $6$ \cite[Section~3]{DGM94}.

\emph{The basic search and Algorithm A.}
If forward checking and the fixing of $L_1$ are removed from Algorithm A, it reproduces the basic search exactly,
including the order of the visited nodes ($2{,}782{,}441$ calls and at most $19$ lines).
This checks the two implementations against each other.

\emph{Two different searches.}
The search with $(4,2,1)$ forbidden was done with both Algorithm A and Algorithm B,
which use different blocks and orders, and neither found a solution.
The two algorithms compute the compatibility table in the same way, so this is not a fully independent check;
the tables themselves are checked below.
The case $(7)$ was done only with Algorithm B.

\emph{The compatibility tables.}
An error in the compatibility table would affect both algorithms.
We therefore checked every entry of the three tables used for Table~\ref{tab:results}
(Algorithm A with $(4,2,1)$ forbidden, and Algorithm B with $(4,2,1)$ and with $(7)$ forbidden) with a separate program.
The program builds each table with the code of the search program and computes each entry again
from the cycle type of the permutation $LM$, where the perfect matchings $L$ and $M$ are regarded as
fixed-point-free involutions: a cycle of length $2k$ of $L\cup M$ gives two cycles of length $k$ of $LM$.
All entries agreed.
The program also checks that the candidates of each block are the $945$ perfect matchings that contain the item of the block.
For Algorithm A, it also checks that, for every perfect matching, the numbers of perfect matchings in each relation with it agree with Table~\ref{tab:types}.

\section{Discussion}\label{sec:discussion}

\subsection{Comparison with Delsarte's linear programming bound}\label{sec:lp}
The perfect matchings of $K_{14}$ form an association scheme in which the classes are the relations (partitions of $7$);
its eigenspaces are also indexed by the partitions $\lambda$ of $7$ \cite[Chapter~VII, (2.4)]{Mac95}, see also \cite[Section~3.5]{BK26}.
For a set $\mathcal{L}$ of perfect matchings and a relation $\mu$ other than the identity relation $(1,1,1,1,1,1,1)$,
let $a_\mu$ be the average number of members of $\mathcal{L}$ in relation $\mu$ with a member of $\mathcal{L}$.
Delsarte's inequalities \cite{Del73} state that
\[
1+\sum_{\mu} a_\mu\,\omega_\lambda(\mu)\ \ge 0\qquad\text{for every partition }\lambda\text{ of }7,
\]
where $\omega_\lambda(\mu)=P_\lambda(\mu)/n_\mu$ is the eigenvalue $P_\lambda(\mu)$ of the relation $\mu$ on the eigenspace $\lambda$,
divided by its valency $n_\mu$ (Table~\ref{tab:types}).
For the lines of a $\pg(6,10,5)$, only the eight relations of Table~\ref{tab:types} can occur,
so we set $a_\mu=0$ for the other relations.
We computed the eigenvalues from the intersection numbers of the scheme and solved the resulting linear program,
which maximizes $|\mathcal{L}|=1+\sum_\mu a_\mu$ under these inequalities and $a_\mu\ge 0$.

\begin{proposition}\label{prop:lp}
The linear programming bound for the number of lines is $143$.
It remains $143$ if any two of $a_{(6,1)}$, $a_{(4,2,1)}$, and $a_{(7)}$ are set to $0$,
and also if any one of the eight variables is set to $0$.
If $a_{(6,1)}$, $a_{(4,2,1)}$, and $a_{(7)}$ are all set to $0$, the bound is $2678/21\approx 127.52$.
\end{proposition}

The bound $143$ follows from three of the inequalities.
The eigenspaces for $\lambda=(6,1)$, $(5,2)$, and $(5,1,1)$ have dimensions $77$, $637$, and $1365$.
Multiply their inequalities by $649/27$, $1040/27$, and $715/9$, respectively, and add them.
For each of the eight relations $\mu$, the coefficient of $a_\mu$ in the sum is $-1$, and the constant term is $142$.
Hence $\sum_\mu a_\mu\le 142$, that is, $|\mathcal{L}|\le 143$.
We verified the other values with rational primal and dual solutions in exact arithmetic.

So the linear programming bound does not decide the existence of a $\pg(6,10,5)$.
It shows that the relations $(6,1)$, $(4,2,1)$, and $(7)$ cannot all be absent at the same time,
but it allows any two of them to be absent.
Theorem~\ref{thm:main} shows that none of them can be absent, so it gives information that the linear programming bound alone does not give.
The bound gives no information on the remaining five relations either, since it stays $143$ if any one of them is excluded.

\subsection{The choice of blocks}
With $(7)$ forbidden, Algorithm B placed at most $9$ lines, so all branches were cut within the first $11$ lines through $01$,
which are placed in the same order as in Algorithm A.
The search took about $4.9$ hours.
For Algorithm A with the same restriction, Knuth's method (Section~\ref{sec:estimates}) estimates about $2.9\times 10^{11}$ recursive calls.
Since the lines are placed in the same order, the difference comes from the blocks examined by forward checking:
instead of the blocks $B_{a,b}$, Algorithm B checks the lines through the points $23$ and $BD$ and the blocks of its last stage.
Thus the choice of blocks has a large effect on the size of the search.

\subsection{Estimates for the remaining relations}\label{sec:estimates}
We estimated the number of recursive calls of Algorithms A and B with Knuth's method \cite{Knu75}.
A probe follows a random path from the root, choosing a child uniformly at random,
and estimates the number of nodes by $1+d_1+d_1d_2+\cdots$, where $d_i$ is the number of children of the $i$th node on the path,
starting from the root.
The probes reproduce the node generation of each algorithm exactly.
Each estimate was computed on the computer of Table~\ref{tab:results} with two threads in $180$ to $300$ seconds,
and it uses between about $9\times 10^4$ and $9\times 10^5$ probes.
We split the probes of each estimate into ten batches of almost equal size.
If the largest and the smallest of the ten batch means differ by more than a factor of $2$,
a few probes dominate the mean, and we mark the estimate with $\dagger$.
Such an estimate is unstable and may be too small:
the estimator is unbiased, but its distribution is heavy-tailed,
so with a finite number of probes the sample mean is more likely to be below the true value than above it.
This criterion is empirical.
For the three searches of Table~\ref{tab:results} in which a comparison is possible,
the ratios of the estimate to the actual number of calls are $1.018$ (A, $(4,2,1)$), $1.030$ (B, $(4,2,1)$), and $1.001$ (B, $(7)$).
Table~\ref{tab:estimates} shows the results with $L_0$ and $L_1$ fixed, together with the ratio of the largest to the smallest batch mean (``Spread'').

\begin{table}[ht]
\centering
\caption{Estimated numbers of recursive calls with $L_0$ and $L_1$ fixed. Values marked with $*$ are actual counts.
``Spread'' is the ratio of the largest to the smallest of the ten batch means of the estimate.
Values marked with $\dagger$ have a spread greater than $2$, and the true value may be larger.}
\label{tab:estimates}
\begin{tabular}{lllll}
\toprule
 & \multicolumn{2}{c}{Algorithm A} & \multicolumn{2}{c}{Algorithm B}\\
\cmidrule(lr){2-3}\cmidrule(lr){4-5}
Forbidden relation & Calls & Spread & Calls & Spread\\
\midrule
$(4,2,1)$   & $4.8\times 10^{10}\,{}^{*}$       & ---    & $2.8\times 10^{10}\,{}^{*}$       & ---\\
$(7)$       & $2.9\times 10^{11}$               & $1.01$ & $4.9\times 10^{8}\,{}^{*}$        & ---\\
$(5,2)$     & $1.8\times 10^{19}$               & $1.03$ & $3.3\times 10^{18}$               & $1.05$\\
$(3,3,1)$   & $1.7\times 10^{19}\,{}^{\dagger}$ & $4.40$ & $8.8\times 10^{18}\,{}^{\dagger}$ & $5.21$\\
$(4,3)$     & $2.2\times 10^{20}$               & $1.07$ & $7.8\times 10^{19}$               & $1.34$\\
$(3,2,2)$   & $2.8\times 10^{28}$               & $1.22$ & $2.5\times 10^{27}\,{}^{\dagger}$ & $2.53$\\
$(2,2,2,1)$ & $2.3\times 10^{29}\,{}^{\dagger}$ & $3.80$ & $3.2\times 10^{28}\,{}^{\dagger}$ & $2.22$\\
none        & $1.3\times 10^{33}\,{}^{\dagger}$ & $4.64$ & $6.6\times 10^{31}\,{}^{\dagger}$ & $2.61$\\
\bottomrule
\end{tabular}
\end{table}

For each of the remaining five relations, both algorithms are estimated to need more than $3\times 10^{18}$ calls.
At the rates observed for Algorithms A and B in Table~\ref{tab:results} (about $2.7\times 10^4$ to $3.0\times 10^5$ calls per second),
this would take more than $10^5$ years on one core.
Our estimation programs also estimate the effect of removing isomorphic configurations at the stage
where the $11$ lines through $01$ are complete.
Such a configuration is a one-factorization of $K_{12}$ on $X\setminus\{0,1\}$ that contains the two factors given by $L_0$ and $L_1$.
If its automorphism group is trivial and it has $h$ pairs of factors whose union is a Hamiltonian cycle,
then exactly $24h$ of the one-factorizations isomorphic to it contain these two factors.
Hence a probe that completes the $11$ lines is counted with the weight $1/(24h)$ in the estimate of the number of isomorphism classes.
For the relations $(5,2)$, $(4,3)$, and $(3,2,2)$, which do not occur between two lines through $01$,
this estimate is between $5.25\times 10^{8}$ and $5.27\times 10^{8}$,
in agreement with the $526{,}915{,}620$ isomorphism classes of one-factorizations of $K_{12}$ \cite{DGM94}.
For each of the five relations, removing isomorphic configurations reduces the estimated number of calls by a factor of about $800$ to $1000$.
The smallest estimate is then about $4\times 10^{15}$ calls (Algorithm B with $(5,2)$ forbidden),
which would still take more than $400$ years on one core at these rates.

\section{Concluding remarks}\label{sec:conclusion}

We proved by exhaustive computer search that a $\pg(6,10,5)$, if it exists, contains two lines in each of the relations $(6,1)$, $(4,2,1)$, and $(7)$.
We list some open problems.
\begin{enumerate}
\item Forbid the remaining relations, in particular $(3,3,1)$ and $(5,2)$.
With the present methods this is estimated to require more than $10^{18}$ recursive calls,
so better methods are needed, for example a formulation as an exact cover problem, SAT solvers, or isomorph rejection.
\item Study the case of automorphisms of order $2$ or $3$, which are not excluded by \cite{Beh09,Coo15}.
Cooper \cite[Section~7.3]{Coo15} studies the fixed points of automorphisms of abstract hyperovals.
For example, since $12$ is not a square, \cite[Theorem~7.9]{Coo15} shows that an involution of a $\pg(6,10,5)$ fixes at most two elements of $X$.
\item Find a proof of Theorem~\ref{thm:main} that does not rely on a computer.
\item Verify the case $(7)$ by another method, for example by Algorithm A
(about $2.9\times 10^{11}$ calls by Table~\ref{tab:estimates}, that is, about $11$ days at the rate in Table~\ref{tab:results}).
\end{enumerate}

\subsection*{Acknowledgments}
The author thanks his supervisor, Yoshio Sano, for his guidance.
This research received no specific funding.

\subsection*{Use of generative AI}
The author designed the basic search and wrote its program; Claude (Anthropic) was later used to change the output format of this program.
Algorithm A was developed with Gemini (Google):
Gemini proposed the use of forward checking and rewrote the basic search with bit operations,
and the fixing of $L_1$ is due to the author.
The author designed Algorithm B and wrote a detailed specification of it, from which Gemini wrote the program.
The author revised the programs of Algorithms A and B several times.
The other programs (the classification in Section~\ref{sec:verification}, the linear program in Section~\ref{sec:lp},
the estimates in Section~\ref{sec:estimates}, and the check of the compatibility tables) were written with Claude.
The author also used Claude to help edit the English text, to check the references and the computations,
and to review the manuscript.
Several versions of both tools were used during this work.
The author reviewed all of this material, ran all computations reported in this paper on his own computer,
and takes full responsibility for the content of this paper.

\subsection*{Conflict of interest statement}
The author declares no conflicts of interest.

\subsection*{Data availability statement}
The source code of the programs used in this paper (the searches, the classification in Section~\ref{sec:verification},
the linear program in Section~\ref{sec:lp}, the estimates in Section~\ref{sec:estimates},
and the check of the compatibility tables in Section~\ref{sec:verification}),
the logs of the searches in Table~\ref{tab:results}, and the outputs of the other computations
are available at \url{https://github.com/Tenji38/pg6105-search}.
The version used in this paper (version~1.0) is archived at Zenodo, \url{https://doi.org/10.5281/zenodo.25144843} \cite{Wat26}.

\end{document}